\documentclass[10pt]{article}

\usepackage[T1]{fontenc}
\usepackage[utf8]{inputenc}
\usepackage{lmodern}
\usepackage[letterpaper,margin=1in]{geometry}
\usepackage{amsmath,amssymb}
\usepackage{microtype}
\usepackage{xurl}
\usepackage[hidelinks]{hyperref}

\hypersetup{
  pdftitle={The Artisan, the Enthusiast and the Herald: Three attitudes towards AI in research mathematics},
  pdfsubject={Artificial intelligence and research mathematics}
}

\title{The Artisan, the Enthusiast and the Herald:\\[0.6ex]
\large Three attitudes towards AI in research mathematics}
\author{Olivier Collin}

\date{\today}

\begin{document}

\maketitle

%\begin{center}
%{\LARGE\bfseries The Artisan, the Enthusiast and the Herald\par}
%\vspace{0.6em}
%{\large Three attitudes towards AI in research mathematics\par}
%\vspace{1.1em}
% Author name(s) and affiliation(s) go here.
%{\normalsize December 2026\par}
%\end{center}
%\vspace{1em}

\begin{abstract}
This is a short article mostly aimed at mathematicians having recently entered research or about to enter graduate studies. It describes three broad categories of attitudes towards the place of AI in research mathematics that one may encounter and briefly sketches where these positions come from, what they entail and some of their main features. Examples from different areas have been highlighted, there are of course many other possible choices, but keeping the text short was a priority for the author. Needless to say, there is some fluidity to take into account when operating such trichotomies\footnote{After completion of this article, the article \cite{Levine} was brought to the author's attention, containing in its introduction another trichotomy whose first two items carry some resemblance to the ones outlined here, but the overall goals have very little in common.} but the hope is to provide some structure to orient young mathematicians and that deeper conversations within the community will highlight an increase - not a decrease - in needs for further developments of mathematics along these three strands.
\end{abstract}

\section*{Introduction}
By the end of 2026, few mathematicians can treat artificial intelligence as someone else's business. It seems clear that those with the most at stake are the people now entering the profession. Students who choose a thesis problem this year may still be proving theorems in the 2060s, and they have to face now, long before anyone knows how the field will evolve, difficult choices : what to learn, what to hand to a machine, and what to insist on understanding themselves. Their professors  can pass on a great deal, but none of them began a career under these conditions, and on this question their advice rests on much less experience than usual. This note is written partly for them. It sets out the attitudes they will meet among more senior colleagues and the reasons behind each, and it ends with practical advice that depends on no one's authority: a way to test those attitudes for themselves. The mathematics of the coming decades will be made by people who are students today, and the habits they form now will shape it more than any spectacular press release.

Among the many events this year, a general-purpose model disproved Erdős's unit distance conjecture~\cite{AlonEtAl}; Levent Alpöge, working with Claude, released a proof of the Riemann hypothesis as a formal Lean proof with no human-readable paper~\cite{AlpogeBanks}; and OpenAI put out more than seven hundred machine-written manuscripts in a single evening~\cite{Science}. Over the same months, twenty-five Fields medalists signed a declaration criticizing the race among AI companies to solve famous problems~\cite{Misalignment}, and the International Mathematical Union endorsed the Leiden Declaration on the use of AI in research~\cite{Leiden}.

It has recently been argued by the author~\cite{Collin} that these developments leave mathematical objects as ideal as they have been since antiquity, but possibly not mathematical truth. A proof produced by a language model is a statistically likely continuation of text, generated by a process that remains opaque to anyone outside it, and when such a proof is accepted, it is on the word of experts or of a proof checker running on fallible software and hardware. Its warrant potentially ends up resting on the methods of the natural sciences.

Reactions among mathematicians vary a great deal, but most fall into one of three attitudes. {\em The Artisan} keeps AI out of research by conviction or simply lack of interest: what gives the work its value is understanding reached by oneself, through sustained focus and personal drive, and through conversations with other people. {\em The Enthusiast} expects AI to be a strong ally, useful as a technical assistant, as a way of connecting areas that usually no single person masters, and as a tireless proof-reader. {\em The Herald} announces that machines will soon do research mathematics on their own; some Heralds welcome the news and others bring it with regret. The first two attitudes are ways of working. 
The third is rather an announcement about the future. Unlike the first two, it can turn out true or false, and the Enthusiast, who uses these tools every day, is best placed to test it.

No doubt there are many more sophisticated analyses of the problems posed by AI in mathematics, a fine example being the article of Klowden and Tao \cite{KlowdenTao}. Also as a piece of practical advice for young mathematicians, it is obvious that the article {\em Use of AI in mathematical research:
A guide for young mathematicians} by Pavel Etingof ( https://math.mit.edu/\textasciitilde etingof/aiuse.pdf ) is and will continue to be a must read for young folks in mathematics.\\

\noindent
{\em Acknowledgements.} This note was written in light of various presentations and discussions around a working groupe held in the Fall 2026 at CIRGET in Montr\'eal on AI and mathematics. The author wishes to thank the various speakers who introduced us to different facets of the theme, in particular Amaury Hayat, Patrick Massot, Gérard Biau and Marouane Il Idrissi, as well as many colleagues, postdocs and students for stimulating discussions. Special thanks should also go to André Joyal for being a wonderful conversationalist on this and many other topics.\\

\noindent
{\em AI Declaration:} Claude Opus 5.5 was used for editorial purposes, writing style and some literature searches for precise references. The trichotomy presented here, the choice of main examples and the philosophical outlook are entirely the responsibility of the author.

\section*{The Artisan}

The Artisan is not necessarily uninformed about AI, nor hostile to it. She or he may have followed every development of the past year and still decided that none of it belongs in their own research. For them, proving a theorem is a way of coming to understand something. It takes months of concentration on one question and the stubbornness to keep going, and it involves the discussions with collaborators and students through which ideas get tested. A solution produced by a machine and handed over would settle the question while skipping the essential part cared about. In the terms of~\cite{Collin}, the Artisan keeps both of the old idealities of mathematics: ideal objects, and truths established by demonstrations that can be retraced step by step, or at least for which there is a strong community warrant.

This position has more going for it than is often admitted. The Fields medalists' declaration puts it plainly when it describes solving problems as ``only a tool and proxy'' for conceptual understanding~\cite{Misalignment}. The Riemann hypothesis episode gives the concern a concrete form: the formal proof was complete and machine-checked before its author felt he knew the surrounding mathematics well enough to write it up~\cite{AlpogeBanks}. There is also the question of training. Intuition is built by trying out different ideas or computations and getting them wrong very often before a correct form arises, and a student who hands that work to a machine may find later that he or she never built it. The practical objections are familiar as well. Language models produce fluent text whose fluency says nothing about its correctness, checking their output can cost more than doing the work oneself, and the most capable systems are proprietary, expensive, and trained on the work of mathematicians who were never asked. The Leiden Declaration lists all of these among its concerns~\cite{Leiden}.

Some Artisans do welcome one kind of machine use. In a proof assistant such as Lean, used without AI, people write the proof and the program checks every step, and what these Artisans look for is verification by small groups who formalize a result together and understand every part of it. The {\em Mathlib} library which was carefully crafted over the years is a wonderful Artisan type project, a fine example being the formalization of Smale's sphere eversion theorem. Patrick Massot, Floris van Doorn and Oliver Nash carried it out to see whether a proof assistant could cope with the geometric intuition of differential topology~\cite{Massot}. The project introduced a format, now in wide use: a \LaTeX{} document whose statements are linked to their Lean versions in a graph of dependencies, so that the informal and formal proofs grow together. Proof assistants used in this way have also reached teaching: at Orsay, Massot has built a library that lets first-year students write Lean proofs that read like ordinary ones, to improve the proofs they write on paper~\cite{MassotTeaching}. The exponential growth of interest and ensuing coding in Lean resulting from AI related developments in mathematics poses serious dilemmas to the Lean community going forward.

The limitation of the Artisan's position is that it governs his own research and not much else. He or she still referees, advises students, reads the literature and sits on hiring committees, and AI now reaches them through each of these professional activities. Suppose one is sent a paper whose key estimate, the authors disclose, was suggested by an AI system and checked in Lean. It has to be decided whether to check that the formal statement says what the paper claims or only the prose, whether the argument might reproduce an uncited source, and how the disclosure should affect the resulting view of the authors' contribution. Someone who has never used AI systems makes these judgments with less information than she or he might like. The same is true when advising students, who have access to the same systems as everyone else. The Artisan's own theorems are not insulated either. In~\cite{Collin}, the literature is modelled as a graph of dependencies, like a blueprint's on a larger scale, in which each result inherits the status of everything it relies on, so a proof he wrote entirely by hand rests partly on a machine's word once it cites a lemma that only a machine has proved. 

\section*{The Enthusiast}

The Enthusiast shares the Artisan's view that understanding is what matters, and expects AI to help her or him get there. They choose the problems, decide what is important, and take responsibility for every line; the machine works for them. Supreme Court justices in the U.S. have teams of clerks working for them, leader of various academic fields in the world have personal assistants helping them, similarly the Enthusiast sees to dramatic increase in quality of LLMs as beneficial assistance for mathematical research. Three uses come up again and again.

A first is technical assistance: checking a computation, testing small cases, writing code for an experiment, finding an estimate or a certificate that works. The most instructive accounts are those where the assistant did more than routine work while the mathematician controlled the proceedings. Jang and Ryu's proof that the iterates of Nesterov's accelerated gradient method converge, a question open since 1983, came out of a long exchange with ChatGPT~\cite{JangRyu}. By Ryu's account, many of the model's arguments looked plausible and failed on inspection, including the first version of the step that turned out to matter. Several of the key ideas nevertheless came from the model, which could not assemble them into a proof; Ryu recognized which suggestions were right and proved them. In~\cite{Collin}, a machine-generated proof is described as something to be tested rather than the trace of an insight, and Ryu's account reads like a description of the testing. The Riemann hypothesis proof has the same structure on an incomparably broader scale. Alpöge describes his argument as a descendant of Stepanov's method for curves over finite fields; it uses chains of theta lifts between unitary groups. The decisive estimate has the shape $x/m+m$, where $m$ is the length of the chain, and the choice $m\approx\sqrt{x}$, which produces the exponent $1/2$, was Claude's suggestion~\cite{AlpogeBanks}. Amaury Hayat's work with Alberto Alfarano and François Charton shows a different mode of assistance~\cite{Hayat}. Lyapunov proved in 1892 that a dynamical system $\dot x=f(x)$ is globally stable if one can find a function $V$ with a strict minimum at the equilibrium, tending to infinity at infinity, and non-increasing along trajectories. Such a function is a certificate of stability, but Lyapunov gave no way of finding one, and no general method is known. Finding $V$ is difficult, but building a system around a given $V$ is easy, so they trained transformers on systems constructed backwards from randomly chosen Lyapunov functions. The resulting models did better than algorithmic solvers, and than humans, on polynomial systems, and found new Lyapunov functions for non-polynomial ones. The machine proposes an explicit formula, and a mathematician or a solver can then check it.

A second use is making connections. Nobody masters more than a few areas, and progress often comes from noticing that a problem in one field has, in effect, been solved in another, or that an insight from another area proves crucial in pushing forward to a conclusion an argument. A system that has read most of the literature can be asked, in plain words, whether a formula, an inequality or a construction has appeared elsewhere. The unit distance disproof is a striking example of the kind of connection involved. Erdős's square grid gives configurations of $n$ points in the plane with $n^{1+c/\log\log n}$ pairs at distance $1$, and he conjectured that $n^{1+o(1)}$ is the truth. The new construction gives $n^{1+\delta}$ pairs for some fixed $\delta>0$ and infinitely many $n$, by replacing the Gaussian integers behind the grid with CM fields obtained from infinite class field towers in the sense of Golod and Shafarevich~\cite{AlonEtAl}. As Thomas Bloom remarked in the companion paper, a disproof required someone who was seriously trying to refute the conjecture, was willing to carry the grid construction over to other number fields, and knew class field theory well enough to do it. Few combinatorialists fit that description. A system that can restate a problem in the language of a distant field takes an important part in such mathematical conversation, whoever ends up writing the proof. It is clear however that using results far afield from one's own areas of erudition comes with challenges in understanding, verifying and communicating that need to be addressed by individuals and, as the use grows, by the community.

A third use is proof-reading. Errors often survive refereeing, a famous pair of articles, \cite{Kollar} and \cite{SchumacherTsuji}, both published in Annals of mathematics between 2004 and 2006 were even proving contradictory statements and it nevertheless took almost 20 years for one official retraction. An AI assistant asked to read a draft the way a hostile referee would will look for sign errors, missing hypotheses and inconsistent notation without getting overworked. It might even find more than that. In a recent paper on $p$-curvature from the viewpoint of topological field theory~\cite{Seidel}, Paul Seidel records that an AI review of an earlier version caught two significant mistakes: a conceptual one, which led him to change strategy, and a technical one, whose fix uses a suggestion from the AI. Such evidence is still rather anecdotal, and false alarms happen, but an alleged error is cheap to check and a real one is expensive to miss. Formal verification is the stronger form of proof-reading, and AI has made it much faster. In the spring of 2026, Hayat and colleagues at Meta reported that a system of AI agents working in parallel had formalized Darij Grinberg's graduate textbook on algebraic combinatorics, more than five hundred pages, in Lean in about a week, with all of its target theorems proved~\cite{Hayat}. Hayat is an Enthusiast in the sense used here. He describes AI as a teammate rather than a replacement, perhaps less reliable than an expert colleague but at home in several fields at once; he checks its proofs himself; and he insists that students keep learning to write proofs on their own. In September, Claude produced a complete Lean proof of Fermat's Last Theorem, following the Darmon--Diamond--Taylor account of Wiles's argument, in about eleven days~\cite{FLT}. Kevin Buzzard pointed out that this adds no new mathematics, but he expects that formalization at this speed could soon accompany research as it is being done, catching errors and reducing the burden on referees. 

A careful Enthusiast works with a few simple rules. He checks everything, prefers outputs that can be verified independently of their source (a counterexample, a computation, a formal proof, a reference he can open), and keeps the choice of questions and the work of understanding for himself. These are close to the recommendations of the Leiden Declaration: treat AI as a tool rather than an author, disclose its use, keep results independently verifiable, and leave responsibility for correctness and attribution with the human authors~\cite{Leiden}. They also match, nearly item by item, the practices proposed in~\cite{Collin} for working with instruments: replicate results with independent variations, document the chain of tools, audit the translation from informal claim to formal statement, guard against manipulation, state honestly what status a result has, and teach all of this to students.

A mathematician may also be an Enthusiast on some projects and prefer to keep working as an Artisan on others. The reasons for drawing the line can be the Artisan's own. A question from a neighbouring field that blocks the main argument, a long verification, or a conjecture one wants tested before spending years on it can go to a machine without much regret, while a problem whose point is the understanding gained by working it out, or a project shared with a doctoral student whose training depends on doing the work, may be kept free of it. Deciding which projects to keep for oneself is a choice of the same kind as those the Enthusiast already makes when she chooses the questions and keeps the work of understanding for herself. Practice can change from one paper to the next, even for the same author. Leonid Polterovich and Egor Shelukhin recently posted a proof that the space of equators on the two-sphere has infinite Hofer diameter, a question open since 1991; by their account ChatGPT found the key lemma and produced all the proofs, while the statements and reductions were already theirs. That is the Enthusiast's way of working at its furthest: the machine supplied the key idea, and the authors decided what to prove and answered for the result. By contrast, a paper Shelukhin wrote with Habib Alizadeh, Dan Cristofaro-Gardiner and Abror Pirnapasov, posted a few weeks later, is definitely on the Artisan's side: it states that AI was not used in its production~\cite{Shelukhin}.

\section*{The Herald}

The Herald announces that machines will soon do research mathematics without us, choosing the problems, proving the theorems, checking the proofs and perhaps even writing the expositions. He may welcome the news, since many open problems might fall within a decade, or she may bring it with regret, as the end of a vocation. The past year has given plenty of food for thought. The unit distance disproof was produced in one shot by a general-purpose model, and Gowers, in the companion paper, called it ``a milestone in AI mathematics'', predicting that humans will find it very hard to compete with machines at solving problems~\cite{AlonEtAl}. OpenAI's announced proof of finite-time blow-up for the three-dimensional Navier--Stokes equations came from an internal system, and the 722 manuscripts of October came from a single unreleased model~\cite{Science}. The plainest instance of heralding so far came in December, when Bhargav Bhatt and János Kollár posted an anonymous proof of resolution of singularities in positive and mixed characteristic, a problem open in general since Hironaka had settled characteristic zero in 1964. The proof is some 4.5 million lines of Lean, accompanied by expositions written by a language model, and in posting it the two algebraic geometers stated that they claimed no part in the mathematics and could not vouch for it~\cite{BhattKollar}.

The graded vocabulary of~\cite{Collin} helps to say what exactly is being announced. It distinguishes results that have only been announced from those corroborated by experts and those corroborated by instruments, and it places understanding on a separate axis. The Herald tends to speak as though the first step on this scale were the last, and as though corroboration by an instrument settled the question of understanding as well. In these terms, the resolution proof has been announced but not corroborated by experts: the two experts who made it public say they cannot vouch for it.

The Enthusiast is in a good position to judge the announcement. Besides the successes that make the news, she sees every day the attempts that fail, the arguments that look right and are not, and the decisions that are still hers to make. Measured against that experience, the announcement rests on three assumptions that might not hold up, even though its most modest claim does.

The announcement assumes, first, that solutions are what matters. Each of this year's machine results came with, or was soon followed by, a good deal of human work. The unit distance disproof was released together with a paper in which nine mathematicians had already digested, simplified and generalized it. Their version gives an exponent of about $1+6\cdot 10^{-38}$, which Sawin has raised to $1.014$; and since $n^{\delta}$ beats $n^{c/\log\log n}$ only when $\log\log n>c/\delta$, the new configurations improve on the grid only for astronomically large $n$. That is the kind of thing one learns by reading a proof, not from its statement. The Riemann hypothesis proof was followed within weeks by a 265-page human-readable guide, several expository accounts, a much shorter formal proof and a proposal for a Polymath project aimed at a readable proof, some of it done with machine help~\cite{AlpogeBanks}. Of the Navier--Stokes manuscript, Javier Gómez-Serrano, who uses AI in his own work, said: ``The paper is not written for humans''~\cite{Science}. A proof that nobody understands answers a question without explaining the answer, and so far the work of turning such proofs into understanding has been done by people, admittedly more and more often with machine help.

The announcement also assumes that the human contribution will be shrinking to very little. Each of the results above began with human decisions about which problems to pose, what to ask, which outputs to trust and what they mean. In the collaborations described earlier the important contributions were shared: Ryu saw what was right in flawed suggestions, and Alpöge chose the strategy while Claude chose the length of the chain.

Finally, it assumes that machine output certifies itself. The day after the 722 manuscripts appeared, three of them were withdrawn because a sign error invalidated the argument of one and the constructions of two others that depended on it~\cite{Science}; the episode is used in~\cite{Collin} to show how an error travels through the graph of results built on it. Formal proofs are far more reliable, but a Lean proof establishes exactly its formal statement, and whether that statement means what mathematicians intend is ultimately a human judgment. This is why, the day after the Riemann hypothesis proof was released, the Lean FRO and the Mathlib Initiative certified that its statement is the standard one~\cite{AlpogeBanks}. The trusted base can fail as well: in September, a bug in Lean's compiled runtime allowed a bogus ``proof'' of Fermat's Last Theorem, using a tactic that adds the compiler to the trusted base, a dependence anyone can detect by asking which axioms a proof uses~\cite{FLT}.

None of this refutes the Herald's most modest claim, that machines solve well-posed problems faster than any human. The Enthusiast need not dispute it. What her experience contradicts is the step from ``machines out-solve us'' to ``we are no longer needed''. Whether understanding can always be recovered from a proof that no human produced is still open, and the Riemann hypothesis is where the question is now being tested.

\section*{Three strands}

In 1993 Arthur Jaffe and Frank Quinn, concerned that ideas coming from physics were entering mathematics before anyone had proved them, proposed to call speculative work ``theoretical mathematics'', to label it clearly, and to reserve the main credit for a theorem for whoever proves it~\cite{JaffeQuinn}. The \emph{Bulletin of the AMS} printed more than a dozen replies, and two of them carried particular weight. Michael Atiyah agreed that heuristic results should be distinguished from proved ones, but objected to the authoritarian tone of the proposal, which he thought would stifle the speculation that new mathematics needs. William Thurston answered that what mathematicians produce is human understanding, that a single scale running from speculation to rigour ignores much of what actually happens in mathematics, and that the reliability of mathematics comes less from formal checking than from mathematicians thinking critically about ideas together~\cite{JaffeQuinn}. The discussion produced no formal rules, and AI sure seems to have changed its terms in various ways. A Lean proof that nobody understands meets Jaffe and Quinn's standard of rigour and fails Thurston's test of understanding, and a machine can now supply the speculation as well as the proof. This article suggests that maybe the time has come to take up the discussion again.

One way to take it up is to let the three attitudes described here correspond to three strands of practice, not entirely separate but clearly distinct in how mathematics is done, circulated and published. The first would hold work done without AI and declared as such, as some papers already are~\cite{Shelukhin}. It already has a constituency: more than six hundred members of the Association for Human Mathematics, founded in September, have pledged to keep AI out of their research altogether~\cite{AHM}. The second would hold work done with AI under human direction, signed by people who answer for it and accompanied by an exact account of what the machine did. The \emph{Journal of AI-Assisted Mathematics}, which Shing-Tung Yau will edit from 2027, is meant for rigorous work of this kind~\cite{Yau}, and standard levels for recording the autonomy and novelty of a machine's contribution have already been proposed~\cite{Feng}. The third would hold results produced by machines with little or no human contribution, posted with their formal proofs and a plain statement of their status, as Bhatt and Kollár did. Hexagon, a repository opened in August after arXiv declined to create a dedicated channel for AI-assisted work, accepts submissions generated entirely by language models~\cite{Hexagon}. The replies of 1993 suggest two precautions. The strands should be chosen rather than imposed, so that a mathematician can move between them from one project to the next, and they should record how a result was obtained rather than rank it, leaving understanding on a separate axis as in~\cite{Collin}. Some researchers already work this way. In December, John Baldwin, Zhenkun Li, Steven Sivek and Fan Ye posted on arXiv an article written without AI that constructs a spectral sequence from knot Floer homology to instanton knot homology. Building on it, they then posted on Hexagon\footnote{See also their excellent Human Declaration in the arXiv note they put out a mere three days after the Hexagon release, dissatisfied with the "distasteful gamification" of mathematics they witnessed on Hexagon following their short publication.} a note announcing that sutured instanton homology is isomorphic to sutured Heegaard Floer homology, as Kronheimer and Mrowka conjectured, because the argument relies on claims that another author obtained with AI assistance~\cite{BLSY}. Nor could the strands be sealed off from one another. A paper in the first that cites a lemma from the third inherits its status, and a machine result usually passes into the second once someone, often helped by a machine, works out why it is true.

\section*{Trying it out, and what it costs}

The article~\cite{Collin} ends by asking whether this passage, from evidence that any reader can relive to reliability vouched for by instruments, is what mathematicians want. The question deserves an answer based on experience as well as on principle. The three attitudes make different predictions about what happens when a mathematician sits down with one of these systems, and they can be tested in an afternoon. Ask a current model to prove a lemma you proved last year, and compare the two arguments. Give it one of your own published papers containing an error you know about and see whether it finds it (manuscripts under review should stay out of this, for obvious reasons). Describe the problem you are working on, ask where something similar has appeared, and check every reference. Ask it to search for counterexamples to a conjecture you suspect is false, in code you can run yourself. Then write down what was right, what was wrong, and how long it took to tell the difference. If feeding the machines with research mathematics strongly disagrees with your principles, you can still make tests with classical material, for example prompt an LLM to give as many different proofs as possible of the triangle inequality for the hyperbolic distance in the Poincar\'e disk, and get a feel for what are the strengths and weaknesses of the result in terms of ease of understanding and overall human grasp of the proofs' gists.

The instrument matters here, especially at research level. Free tiers ration the strongest models or leave them out altogether, and an experiment run with a weak model mostly measures the model; for serious research they are not enough. At the time of writing, the standard plans of the main providers cost about twenty dollars a month, and the plans that give fuller access to the strongest models cost between one and five hundred. On a graduate stipend that is a real expense, and the systems behind this year's most publicized results were not for sale at any price. The Leiden Declaration counts this dependence, and the inequality it creates between researchers, among the threats to the discipline~\cite{Leiden}.

For students, the realistic options lie mostly with institutions. Many universities now license these systems for all their students, sometimes at the higher tiers, under agreements that also keep conversations out of the providers' training data, which matters for unpublished ideas. Where no such licence exists, a department can argue for one as it would for any commercial research tool, such as a site licence for computer algebra software, or it can buy higher-tier access for its graduate students the way it buys them computers. An advisor can include AI access in a grant budget where the funding agency allows it. AI companies also run academic programmes offering discounted seats or research credits; these are worth asking about, but they are usually time-limited and no basis for planning a thesis. Open-weight models are the remaining route, and they have become serious: one released at the end of 2025 reached gold-medal level on the problems of that year's International Mathematical Olympiad~\cite{DeepSeekMath} and they point towards the public alternatives to commercial technology that the Leiden Declaration asks governments to fund~\cite{Leiden}. Mathematical societies could do more here than any individual, by negotiating access on behalf of members who have no institution to do it for them.

None of these arrangements removes the cost of checking, which is paid in time rather than money and falls on whoever signs the paper. Moreover there are also environmental costs involved and those are not yet well quantified, as these tools are used on a broader and broader scale. Whatever one's starting point, an afternoon spent with a capable instrument probably says more than another round of announcements by Alp\"oge and friends.

\bigskip
\noindent
{\em D\'epartement de math\'ematiques, Universit\'e du Qu\'ebec \`a Montr\'eal}\\
\texttt{collin.olivier@uqam.ca}

\end{document}